\documentclass[a4paper,12pt]{article}

\usepackage{amsmath, wrapfig}
\usepackage{dsfont, a4wide, amsthm, amssymb, amsfonts, graphicx}
\usepackage{fancyhdr, xspace, psfrag, setspace, supertabular, color, enumerate}
\usepackage{hyperref}
\usepackage{bbm}

\newtheorem{theorem}{Theorem}[section]
\newtheorem{proposition}[theorem]{Proposition}
\newtheorem{lemma}[theorem]{Lemma}

\newtheorem{definition}[theorem]{Definition}

\newtheorem*{example*}{Example}

\def\a{\alpha}
\def\b{\beta}

\def\d{\delta}

\def\cf{\mathcal{F}}
\def\ct{\mathcal{T}}
\def\cp{\mathcal{P}}
\def\cs{\mathcal{S}}

\def\Z{\mathbb{Z}}
\def\F{\mathbb{F}}

\DeclareMathOperator{\rk}{rk}
\DeclareMathOperator{\sr}{sr}

\DeclareMathOperator{\codim}{codim}

\title{A rank on order-$4$ tensors and exponentially small density for subsets of $\mathbb{Z}_4^n$ without 4-term progressions}
\author{Thomas Karam\footnote{School of Mathematical Sciences, Shanghai Jiao Tong University. Email: \texttt{thomaskaram@sjtu.edu.cn}. This research is supported by the National Natural Science Foundation of China, grant number W2633011.}}

\begin{document}
\maketitle

\begin{abstract}

We establish that if a subset $A$ of $\Z_4^n$ contains no arithmetic progressions of length $4$ with pairwise distinct terms then $|A| \le 3 e^{-n/200} 4^n$, overcoming the exponential barrier for this problem. The main auxiliary tool is a notion of rank on order-$4$ tensors defined by considering projections of that tensor. Here, this collection is chosen to satisfy a multilinear degree criterion, adjusted so that the indicator tensor of a progression-free subset of $\Z_4^n$ simultaneously has rank no lower than the number of large mod-$2$ sections of $A$ and has rank at most $e^{-n/200} 2^n$.

\end{abstract}

\tableofcontents

\section{Introduction}

\subsection{History of the problem and main result}

The cap-set problem asks for the size of the largest subset $A$ of $\F_3^n$ such that no solutions to the equation $x+y+z=0$ (equivalently, $A$ contains no non-degenerate length-$3$ arithmetic progression) may be found in $A \times A \times A$ aside from the “degenerate” solutions of the type $(x,x,x)$. (If even these degenerate solutions are not allowed, this then forces $A$ to be empty.) In \cite{Meshulam} Meshulam established that the density $|A|/|\F_3^n|$ is at most a multiple of $1/n$, which implies in particular the qualitative statement that the density $|A|/|\F_3^n|$ must tend to $0$ with $n$. Although this theorem was historically proved later (1995) than Roth’s theorem (1953), its proof provides a simpler model case for Roth’s theorem \cite{Roth}. (The broader role of finite fields as model cases to attempt first before attempting analogues in the integers has been discussed more broadly in the surveys of Green \cite{Green}, Wolf \cite{Wolf} and Peluse \cite{Peluse}.)

The bounds in Meshulam’s theorem were later improved by Bateman and Katz \cite{Bateman Katz} to a bound of the type $|A|/|\F_3^n| = O(n^{-(1+a)})$ with $a>0$, yet it remained unknown whether this bound could be improved to be exponentially small in $n$. In \cite{Croot Lev Pach}, Croot, Lev, and Pach obtained an exponential bound for subsets of $\Z_4^n$ with no non-degenerate length-$3$ progression. After that, in \cite{Ellenberg Gijswijt}, Ellenberg and Gijswijt used a similar method to solve the cap-set problem. This result was obtained in two papers of Croot, Lev, Pach \cite{Croot Lev Pach}, using a polynomial method. The central idea was then reformulated by Tao \cite{Tao} in a way that treats the three variables more symmetrically, in terms of a notion of rank on order-$3$ tensors called the slice rank. 

In that reformulation and several later expositions of the proof, the exponentially small bound is established using the following strategy. We define an order-$3$ tensor $T_A: A \times A \times A \to \F_3$ by \begin{equation} T_A(x,y,z) = 1_{x+y+z=0}; \label{definition of T_A for slice rank} \end{equation} our assumption on the lack of nondegenerate solutions to $x+y+z = 0$ in $A \times A \times A$ then determines $T_A$ to be a diagonal tensor, that is, \begin{equation} T_A(x,y,z) = 1_{x=y=z}. \label{is diagonal for slice rank} \end{equation} The remainder of the proof consists in two arguments. The first uses \eqref{is diagonal for slice rank} to establish the lower bound $\sr T_A \ge |A|$ (in fact an equality, extending the familiar matrix fact that the identity matrix has full rank). The second uses \eqref{definition of T_A for slice rank} and polynomial descriptions of the property $x+y+z=0$ to obtain an upper bound $\sr T_A = O(C^n)$ for some $C<3$.

One may reasonably ask how far this strategy may be taken to tackle generalisations and variants of the cap-set problem, such as the case of four-term progressions in $\F_5^n$, as suggested in \cite{Tao}. Although the first argument is highly robust, the second argument does not systematically extend as desired, leading to a situation where it is not yet well understood in which settings the slice rank obstruction and/or suitable rank obstructions may be used to obtain exponentially small density upper bounds. Whether a setting lends itself to that method or not is has so far been usually determined by whether attempts to obtain an exponential separation between the slice rank of the tensor analogous to $T_A$ and the maximum possible slice rank succeeds or fails.

A recent paper of Karingula and Lovett \cite{Lovett Karingula} discusses limitations of the slice rank method: in several settings, including that of progressions with length $4$ or higher, the analogue of the above tensor $T_A$ has full slice rank, obstructing an immediate adaptation of the slice rank proof used for the cap-set problem.

In the present paper we focus on the case of length-$4$ progressions in $\Z_4^n$. After it had been proved that capsets in $\F_3^n$ must have exponentially small density, the question of extending this exponential bound to the setting of Theorem \ref{Main exponential bound} was suggested as one natural successor question: for instance it was mentioned in the survey \cite{Pach} of Pach and listed as Problem 4 by Kalai \cite{Kalai}. We design a notion of rank on tensors well-suited for the purpose of establishing that subsets of $\Z_4^n$ with no non-degenerate length-$4$ progressions must be exponentially small.

\begin{theorem} \label{Main exponential bound}

Let $A$ be a subset of $\Z_4^n$ such that $A^4$ does not contain any arithmetic progression with four pairwise distinct terms. Then \[|A| \le 3 e^{-n/200} 4^n.\] 

\end{theorem}

As $\Z_4$ admits divisors of zero, it will be convenient for us to write an element $x$ of $\Z_4$ as $(r,a)$ where $(r,a)$ is the unique element of $\F_2^n \times \F_2^n$ such that the equality $r+2a=x$ holds after canonical injection of $r,a,x$ into $\Z$. We write $\pi:\Z_4 \to \F_2$ for the projection modulo $2$: if $x = (r,a)$ then $\pi(x) = r$.

Throughout our proof, we will fix $A \subset \Z_n^4$ satisfying the assumption of Theorem \ref{Main exponential bound}, and for every $r \in \F_2^n$ write $S_r$ for the mod-$2$ sections with residue $r$, that is, for the set of $x \in \Z_4^n$ such that $x=(r,a)$ for some $a \in \F_2^n$.

With these notations, a (possibly degenerate) length-$4$ arithmetic progression with common difference $d$ is a $4$-tuple of the type \begin{equation} ((r,a), (s,b), (r,a+d), (s,b+d)) \label{format of a 4AP} \end{equation} for some $r,s,a,b,d \in \F_2^n$. This observation had been made by Elsholtz and Pach in \cite{Elsholtz Pach}.

\subsection{A relevant rank notion}

We next describe the rank notion which we will be using throughout the proof. Before defining the rank notion itself, let us introduce a simpler rank notion which by itself will not be used in the proof but introduces a viewpoint central to the main rank notion that we will use.

Consider pairwise disjoint finite sets $X^1,\dots,X^k$ partitioning a set $X$, and pairwise disjoint sets $Y^1,\dots,Y^l$ partitioning a set $Y$. If $\F$ is a field, then we can view the matrix $M:X \times Y \to \F$ as a block matrix in the familiar way, with block matrices $M^{i,j}: X^I \times Y^j \to \F$ with $i \in [k]$ and $j \in [l]$. From this matrix we can obtain a new “collapsed” matrix by replacing each block by a single scalar. In particular, we can choose functions $f: X \to \F$ and $g: Y \to \F$, and for every $(i,j) \in [k] \times [l]$ collapse the block $M^{i,j} $ into the scalar \[ (f \otimes g).M^{i,j} = \sum_{x \in X^i, y \in Y^j} f(x) g(y) M(x,y). \] We can define the entries of the “collapsed” matrix $M_{f,g}:[k] \times [l] \to \F$ by \[M_{f,g}(i,j) = (f \otimes g).M^{i,j}.\] One can then define a notion of \emph{collapsed rank} on $M$ by taking the maximum possible rank of the matrices $M_{f,g}$ over all choices of $(f,g)$.

In our setting, the roles of the row and column indices will be played respectively by the residues modulo $2$ (that is, quantities arising as $r,s$ in \eqref{format of a 4AP}, whereas the roles of different entries within each block will be played by the quotient modulo $2$ (that is, quantities arising as $a,b$ in \eqref{format of a 4AP}).

There are two main additional complications in our definition that we have not yet described. The first is that it is necessary to account for the terms $a+d,b+d$ arising in the last two elements in \eqref{format of a 4AP}. As a result, different entries within each block will be indexed, both horizontally and vertically, by pairs of elements of $\F_2^n$ rather than by a single element of $\F_2^n$.

The second is that in the above collapsed rank, all choices of $(a,b)$ have been allowed. For reasons that we will discuss in a moment, and that are central to the proof, we will need a definition where we can choose on which range of pairs $(a,b)$ we take the maximum rank rather than having to take it on all such pairs.

The main definition of rank that will be useful to us will then be the following. We write $\cf_A$ for the set of functions from $\F_2^n \times \F_2^n \to \F_2$ that vanish everywhere outside of $\cup_{r \in \F_2^n} S_r \times S_r$.

\begin{definition}\label{Main rank definition}

Let $A$ be a subset of $\Z_4^n$, let $T: A^4 \to \F_2$ be an order-$4$ tensor. Let $f,g \in \cf_A$. We define the \emph{collapsed tensor} $T_{f,g}: \F_2^n \times \F_2^n \to \F_2$ to be the matrix defined by \begin{equation}(T_{f,g})(r,s) = \sum_{(\a,\a’) \in S_r \times S_r} \sum_{(\b,\b’) \in S_s \times S_s} f(\a,\a’) g(\b,\b’) T((r,\a), (s,\b), (r,\a’), (s,\b’)) \label{definition of Tfg} \end{equation} for every $r,s \in \F_2^n$. For every non-empty subset $\ct$ of $\cf_A \times \cf_A$, we define the \emph{collapsed rank of $T$ with respect to $\ct$}, denoted by $\rk_{\ct} T$, by \[\rk_{\ct} T = \max_{(f,g) \in \ct} \rk T_{f,g},\] where the rank of the matrix $T_{f,g}$ is taken over the field $\F_2$.

\end{definition}

We write $\ct_{\mathrm{full}}$ for $\cf_A \times \cf_A$, which is the largest possible allowed subspace for the functions $f,g$ in the above definition.

\subsection{The proof structure and main difficulties}

We will work with the order-$4$ tensor $T_A: A^4 \to \F_2$ defined by $T_A(x,y,z,t) = 1$ whenever $(x,y,z,t)$ is an arithmetic progression (even if degenerate) and $T_A(x,y,z,t) = 0$ otherwise. This tensor takes a coefficient $1$ at every “diagonal” position $(x,x,x,x)$. However, we note that unlike the tensor used in the setting of capsets in $\F_3^n$, there are other non-zero positions where this tensor takes non-zero values and it is hence not equal to the “identity” tensor. More precisely, our assumption on $A$ together with \eqref{format of a 4AP} provide that $T_A(x,y,z,t) = 1$ if and only if the following three conditions are satisfied: \[x=z,y=t,\pi(x) = \pi(y).\]

Our proof strategy will aim to combine a lower bound argument on the collapsed rank of the tensor $T_A$ with an upper bound on that rank, as in the slice rank solution to the cap-set problem for length-$3$ progressions in $\F_3^n$. The main subtleties that the reader already familiar with that solution may wish to be aware of while reading the present proof are as follows. 

Let us begin by taking $\ct = \ct_{\mathrm{full}}$. First, unlike in the case of the slice rank solution to the capset problem in $\F_3^n$, the lower bound on the collapsed rank of $T_A$ that we will obtain is not the size of $A$ itself, but rather the number of non-empty sections $\{a \in \F_2^n: (r,a) \in A\}$. Second, taking $\ct$ to be full does not provide an upper bound on the collapsed rank of $T_A$ that would allow us to conclude Theorem \ref{Main exponential bound}. To guarantee a strong enough upper bound on the rank of the collapsed rank of $T_A$ we will in $\ct$ resort to forbidding functions that, viewed as polynomials, have degree not too high. Third, having this restricted set $\ct$ in turn perturbs the lower bound argument, and it will be necessary to obtain a robust variant, paying in the process the acceptable price that the lower bound on the collapsed rank of $T_A$ becomes the number of large enough sections of $A$ instead of the number of non-empty sections of $A$.

The remainder of the paper is organised as follows. In Section \ref{Section: The rank lower bound and its proof} we establish the lower bound on the collapsed rank $\rk_{\ct} T_A$, first in the setting where $\ct = \ct_{\mathrm{full}}$ and then in the restricted setting. In Section \ref{Section: The rank upper bound and its proof} we obtain the upper bound on the collapsed rank, \emph{using} our restriction that $\ct$ does not involve any polynomials with degree not too high. Finally, in Section \ref{Section: Obtaining exponentially small density} we put both arguments together, by selecting favorable choices of parameters, to conclude the proof of Theorem \ref{Main exponential bound}.

To reduce heavy notations we will often refer to the order-$4$ tensor $T_A$ as $T$, particularly when other indices (such as $f,g$) are already present, as $T_A$ is the only order-$4$ tensor that will be considered throughout the remainder of the paper.

\section*{Acknowledgements}

The author is grateful for exchanges with AI during the preparation of this manuscript. Although many of the central proof ideas originated with the author, these discussions were helpful in writing an intermediate version of the argument more efficiently. This intermediate version was then reworked and simplified by the author, and the writing of the final paper took place without AI involvement (aside from a final proofreading pass, which was then implemented critically by the author). Of course, the author takes full responsibility for the manuscript.

\section{The rank lower bound and its proof} \label{Section: The rank lower bound and its proof}

In this section we show that, for the set $\ct$ that we will use in the final deduction (and which we will define in this section), the collapsed rank of $T_A$ with respect to $\ct$ is at least the number of large sections of $A$.

Let us first discuss the set $\ct$ itself, which will be defined in terms of polynomials. Throughout the paper, all polynomials considered on any vector space over $\F_2$ will only involve powers $0$ and $1$, since the square is the identity on $\F_2$. 

If $k \ge 1$ is an integer, then a basis of the linear space of functions from $\F_2^n$ to $\F_2$ is provided by the monomials of the type $\prod_{i \in I} x_i$ where $I \subset [n]$. It is straightforward to check this, even without any Fourier analysis interpretation, as the indicator of any of the $2^n$ singletons $1_{x=h}$ can be expressed as \begin{equation} \prod_{i \in [n]} (x_i+h_i+1).\label{expression of singleton indicator} \end{equation} As a result, we may define the \emph{degree} of a function $f: \F_2^n \to \F_2$ to be the degree of the unique polynomial representing $f$ in this basis. For any degree $k \ge 0$ and every linear subspace $U$ over $\F_2$, we write $\cp_{\le k}(U)$ for the set of functions from $U$ to $\F_2$ with degree at most $k$. It will also be convenient for us to define $\cp_{\le k}(U) = \{0\}$ for every integer $k<0$.

Let $1 \le q \le n$ be an integer to be fixed later. For our proof of the upper bound on the collapsed rank of $T_A$ in \ref{Section: The rank upper bound and its proof} to work we will take $\ct =\ct_q$, where \[\ct_q = \{(f,g) \in \cf_A \times \cf_A: f_{|S_r \times S_r}, g_{|S_r \times S_r} \in \cp_{2n-2q}(\F_2^n \times \F_2^n) \text{ for every } r \in \F_2^n\}.\]

We write \[D_{n,q} = \sum_{i=0}^{q-1} \binom{n}{i}\] for the codimension of $\cp_{\le n-q}(\F_2^n)$ inside the space of functions from $\F_2^n$ to $\F_2$, and for every integer $t \ge 0$ let \[\cs_{\ge t} = \{r \in \F_2^n: |S_r| \ge t\}\] be the set of sections of $A$ that have size at least $t$. With that notation, the lower bound that we shall establish can be written as follows.

\begin{proposition} \label{Main lower bound}

If $A$ is a subset of $\Z_4^n$ with no non-degenerate length-$4$ arithmetic progressions, then \[\rk_{\ct_q} T_A \ge |\cs_{\ge 2D_{n,q} +1}|.\]

\end{proposition}

As a first model case for the proof, let us consider the case where we instead take $\ct= \ct_{\mathrm{full}}$. In this case, the appropriate conclusion is that the rank of $T_A$ is at least the number of non-empty sections of $A$.

\begin{proposition} \label{Model case with full ct}

If $A$ is a subset of $\Z_4^n$ with no non-degenerate length-$4$ arithmetic progressions, then \[\rk_{\ct_{\mathrm{full}}} T_A = |\{r \in \F_2^n: S_r \neq \emptyset\}| = |\cs_{\ge 1}|.\]

\end{proposition}

\begin{proof}

Recall from the introduction that the tensor $T_A$ takes the value $1$ at $4$-tuples of the type $(x,y,z,t)$ with $x=z,y=t,\pi(x)=\pi(y)$ and the value $0$ elsewhere, and recall the definition \eqref{definition of Tfg} of the entries of the collapsed tensor $T_{f,g}$. In the expression \[T_{f,g}(r,s) = \sum_{(\a,\a’) \in S_r \times S_r} \sum_{(\b,\b’) \in S_s \times S_s} f(\a,\a’) g(\b,\b’) T((r,\a), (s,\b), (r,\a’), (s,\b’)), \] the only $4$-tuples $(\a,\a’,\b,\b’)$ that may contribute to the sum are those satisfying $\a=\a’, \b=\b’$, and $r=s$, so the expression simplifies to  \[T_{f,g}(r,s) = 1_{r=s} \sum_{\a \in S_r} \sum_{\b \in S_s} f(\a,\a) g(\b,\b) \] which then factors as \[ T_{f,g}(r,s) = 1_{r=s} \left(\sum_{\a \in S_r} f(\a,\a) \right)  \left(\sum_{\b \in S_s} g(\b,\b) \right).\]

The matrix $T_{f,g}$ is therefore a diagonal matrix, so its rank is equal to its number of non-zero entries. We have $T_{f,g}(r,r) = 0$ whenever the section $S_r$ is empty. Conversely, choosing the function $f$ so that for each non-empty section $r$ the function $f(\a,\a)$ takes the value $1$ for one element $\a \in S_r$ and the value $0$ at all other $\a \in S_r$ and then taking (for instance) $g=f$, we obtain that $T_{f,g}(r,r) = 1$ whenever $S_r$ is non-empty. This establishes that the rank of $T_{f,g}$ is the number of non-empty sections $S_r$, as desired.\end{proof}

It is worth remarking at this stage that requiring a function $\F_2^n \to \F_2$ to be zero outside some specified set pushes its degree \emph{upwards}. We note in particular that the expression \eqref{expression of singleton indicator} of an indicator at a singleton has maximum degree. As a result, the choices that we made for the functions $f,g$ in the last step of the proof of Proposition \ref{Model case with full ct} are no longer available when we require $f,g \in \ct_q$, and we need to find other suitable functions.

Whenever $r$ belongs to $\cs_{\ge 2D_{n,q} +1}$, we will construct the functions $f$ and $g$ as follows: we will take $g=f$ (as the roles of the two functions are symmetric), and define \[f = \sum_{r \in \F_2^n} f_r,\] where $f_r: \F_2^n \times \F_2^n \to \F_2$ is a function vanishing everywhere outside of the square section $S_r \times S_r$ and with degree at most $2n-2q$. In turn, we will choose the functions $f_r$ to be products $\mu_r \nu_r$, where $\mu_r, \nu_r:\F_2^n \to \F_2$ are functions vanishing everywhere outside of $S_r$, with degree at most $n-q$, and such that \[\sum_{u \in S_r} \mu_r(u) \nu_r(u) = 1:\] as the quantity on the left-hand side is also \[ \sum_{u \in S_r} f(u,u) = \sum_{u \in S_r} f_r(u,u),\] we then obtain $T_{f,g}(r,r) = 1$, which finishes the proof of Proposition \ref{Main lower bound}

There remains to establish that such functions $\mu_r, \nu_r$ exist, provided that $r \in \cs_{\ge 2D_{n,q} +1}$, which is achieved by proving the following elementary lemma.

\begin{lemma} \label{inner product lemma}

Let $Z$ be a subset of $\F_2^n$ with $|Z| \ge 2D_{n,q} +1$. Then there exist functions $\mu, \nu \in \cp_{\le n-q}(\F_2^n)$ which vanish everywhere outside of $Z$ and satisfy \[\sum_{u \in Z} \mu(u) \nu(u) = 1.\]

\end{lemma}

\begin{proof}

The set $V$ of functions from $\F_2^n$ to $\F_2$ which vanish everywhere outside of $Z$ is a linear subspace with dimension equal to $|Z|$. Meanwhile the linear subspace $\cp_{\le n-q}(\F_2^n)$ has codimension $D_{n,q}$, so \[\dim (V \cap \cp_{\le n-q}(\F_2^n)) \ge \dim V - \codim \cp_{\le n-q}(\F_2^n) \ge D_{n,q} + 1.\] By Gaussian elimination, the linear map $\Phi$ with domain $V$ defined by \[\nu \to \left(\sum_{u \in Z} \mu(u) \nu(u)\right)_{\mu \in V \cap \cp_{\le n-q}(\F_2^n)} \] has kernel with codimension $\dim (V \cap \cp_{\le n-q}(\F_2^n))$ inside $V$. Meanwhile the codimension of $V \cap \cp_{\le n-q}(\F_2^n)$ inside $V$ is at most the codimension $D_{n,q}$ of $\cp_{\le n-q}(\F_2^n)$ inside $\F_2^n$. Hence \[\codim_V \ker \Phi> \codim_V \cp_{\le n-q}(\F_2^n), \]so there exists $\nu \in (V \cap \cp_{\le n-q}(\F_2^n)) \setminus \ker \Phi$, that is, we obtain \[\sum_{u \in Z} \mu(u) \nu(u) \neq 0.\] for some $\mu \in V \cap \cp_{\le n-q}$. This provides the desired pair $(\mu, \nu)$ in Lemma \ref{inner product lemma} and hence finishes the proof of Proposition \ref{Main lower bound}. \end{proof}

\section{The rank upper bound and its proof} \label{Section: The rank upper bound and its proof}

In this section we obtain upper bounds on the collapsed rank of $T_A$ with respect to $\ct_q$ for the set $\ct_q$ that we introduced in the previous section.

For every integer $k \ge 0$, let $E_{n,k}$ be the dimension $\sum_{i=0}^{k} \binom{n}{i}$ of the set $\cp_{\le k}(\F_2^n)$ of polynomials on $\F_2^n$ with degree at most $k$ whenever $k \ge 0$, and let $E_{n,k} = 0$ if $k<0$. We will obtain the following estimate.

\begin{proposition} \label{Main upper bound}

If $A$ is a subset of $\Z_4^n$, then \[\rk_{\ct_q} T_A \le E_{n,n-2q}^2.\]

\end{proposition}

Whenever $f:\F_2^n \times \F_2^n \to \F_2$ is a function, we define the function $\sigma f: \F_2^n \to \F_2$ by \[(\sigma f)(d) = \sum_{x \in \F_2^n} f(x,x+d).\]

If $f,g: f:\F_2^n \times \F_2^n \to \F_2$ are functions, we may express the coefficients of the matrix $T_{f,g}$ in terms of the values of $\sigma f$ and $\sigma g$. Recall the expression \eqref{definition of Tfg} of these coefficients from the introduction. Defining \[f_r = f 1_{(\a,\a’) \in S_r \times S_r}, g_s = g 1_{(\b,\b’) \in S_s \times S_s}\] to be the functions $f$ and $g$ with coefficients replaced by $0$ outside $S_r \times S_r$ and $S_s \times S_s$ respectively, we may rewrite \eqref{definition of Tfg} by replacing $f,g$ by $f_r,g_s$ and extending the ranges of the summation indices $(\a,\a’)$ and $(\b,b’)$ to $\F_2^n \times \F_2^n$, providing \[T_{f,g}(r,s) = \sum_{(\a,\a’) \in \F_2^n \times \F_2^n} \sum_{(\b,\b’) \in \F_2^n \times \F_2^n} f_r(\a,\a’) g_s(\b,\b’) T((r,\a), (s,\b), (r,\a’), (s,\b’)).\] We also recall from the introduction the general form \[((r,a), (s,b), (r,a+d), (s,b+d))\] of a length-$4$ progression. We have $d=r+s$ modulo $2$, which allows us to obtain \[T_{f,g}(r,s) = \sum_{\a \in \F_2^n} \sum_{\b \in \F_2^n} f_r(\a,\a+r+s) g_s(\b,\b+r+s)\] and hence the description of the entries of $T_{f,g}$ as the product \begin{equation} T_{f,g}(r,s) = (\sigma f_r)(r+s) (\sigma g_s)(r+s). \label{product identity for upper bound}\end{equation}

We next study the relationship between the degrees of a function $f: \F_2^n \times \F_2^n \to \F_2$ and $\sigma f$. More precisely, we show that the difference between the degree of the function and the maximum degree possible on the function’s domain does not decrease when moving from $f$ to $\sigma f$. 

\begin{lemma} \label{degree upper bound}

Let $k \ge 0$ be an integer. If $f \in \cp_{\le k}(\F_2^n \times \F_2^n)$ then $\sigma f \in \cp_{\le k-n}(\F_2^n)$.

\end{lemma}

\begin{proof}

Let $f \in \cp_{\le k}(\F_2^n \times \F_2^n)$. The function $(\a,\a’) \to f(\a,\a’)$ may be written as a multilinear polynomial in the $2n$ variables $\a_i,\a_i’$ with $i \in [n]$. We next substitute $\a’=\a+d$: doing so leads to a function $(\a,d) \to f(\a,\a+d)$ with the same degree, but when expanding the expression of $f$ in the variables $\a_i,\d_i$ with $i \in [n]$, it is possible that powers of $2$ and more arise; if they do, then we can replace them with the first power without changing the value of the resulting polynomial nor increasing the degree. 

The polynomial $P: \F_2^n \times \F_2^n \to \F_2$ obtained at this stage is a linear combination of multilinear polynomials of the type \[P_{I,J} = \left(\prod_{I \in I} \a_i\right) \left(\prod_{j \in J} d_j \right),\] where $I,J \subset [n]$, and with degree at most $k$. We have \[(\sigma f)(d) = \sum_{\a \in \F_2^n} f(\a,\a+d) = \sum_{\a \in \F_2^n} P(\a,d),\] so let us study the effect of summation with respect to $\a$ on any of the above multilinear polynomials.

If $I \neq [n]$, then $\sum_{\a \in \F_2^n} P_{I,J}(\a,d) = 0$, since flipping the value of some coordinate $i \in [n] \setminus I$ leaves $P_{I,J}(\a,d)$ unchanged. If instead $I = [n]$, then $\sum_{\a \in \F_2^n}P_{I,J}(\a,d)$ simplifies to the polynomial $\prod_{j \in J} d_j$, which has degree at most $k-n$. (If $k<n$ then there cannot be any such monomials.) This establishes that $P$ has degree at most $k-n$, as desired. \end{proof}

The upper bound on the degree which we have just shown provides us with a corresponding upper bound for the collapsed rank of $T_A$ with respect to $\ct$.

\begin{proof}[Proof of Proposition \ref{Main upper bound}]

Let $(f,g) \in \ct_q$. For all $r,s$ the functions $f_r,g_s$ have degrees at most $2n-2q$, so by Lemma \ref{degree upper bound} the functions $\sigma f_r$ and $\sigma g_s$ have degrees at most $n-2q$.

If $n-2q<0$, then $\sigma f_r = 0$ (and $\sigma g_s = 0$), so by the product identity \eqref{product identity for upper bound} we have $T_{f,g}(r,s) = 0$; as this applies to all $r,s$ we have $T_{f,g} = 0$, and deduce $\rk_{\ct_q} T_{f,g} = 0$, so $\rk_{\ct_q} T = 0$ by taking the maximum.

Throughout the remainder of the proof we assume $n-2q \ge 0$. The functions $s \to \sigma f_r (r+s)$ and $r \to \sigma g_s (r+s)$ are still polynomials with degree at most $n-2q$, which we may respectively write as \begin{align*} \sigma f_r (r+s) &= \sum_{I \subset [n]: |I| \le n-2q} \lambda_{r,I} \prod_{i \in I} s_i
\\\sigma g_s (r+s) &= \sum_{J \subset [n]: |J| \le n-2q} \lambda’_{s,J} \prod_{j \in J} r_j\end{align*} for some scalars $\lambda_{r,I}, \lambda_{s,J}'$. Substituting in the product identity \eqref{product identity for upper bound} and rearranging by gathering separately terms depending on $r$ and terms depending on $s$ provides \[ T_{f,g}(r,s) = \sum_{I,J \subset [n]: |I|,|J| \le n-2q} \left(\lambda_{r,I} \prod_{j \in J} r_j \right) \left(\lambda’_{s,J} \prod_{i \in I} s_i \right),\] establishing that the terms in the second parentheses span all rows of the matrix $T_{f,g}$. The number of such terms is at most the number $E_{n,n-2q}^2$ of possibilities for the pair $(I,J)$, so the rank of $T_{f,g}$ is at most $E_{n,n-2q}^2$. Taking the maximum over all $(f,g) \in \ct_q$ concludes the proof. \end{proof}

\section{Obtaining exponentially small density} \label{Section: Obtaining exponentially small density}

In this section we combine Proposition \ref{Main lower bound}, Proposition \ref{Main upper bound}, and a suitable parameter choice to finish the proof of Theorem \ref{Main exponential bound}.

Proposition \ref{Main lower bound} and Proposition \ref{Main upper bound} together establish that the number of sections of $A$ with size at least $2D_{n,q} +1$ is at most $E_{n,n-2q}^2$. Bounding above the size of these sections by their maximum possible size $2^n$ and the size of the other sections by $2D_{n,q}$ provides the upper bound

\begin{equation}|A| \le (E_{n, n-2q}^2) (2^n) + (2^n) (2D_{n,q}) = 2^n (E_{n, n-2q}^2 + 2D_{n,q}). \label{bound on A in terms of both auxiliary quantities}\end{equation}

There remains to adjust the value of $q$ in order for this bound to be small enough to provide Theorem \ref{Main exponential bound}. Here the main technical challenge comes from the squaring of $E_{n,n-2q}$, as without the square, picking $q=\lceil n/3 \rceil$ would immediately lead to both $D_{n,q}$ and $E_{n-2q}$ being essentially the sum of the first $n/3$ binomial coefficients and hence that they are exponentially small compared to $2^n$. We will still take $q$ to be of the type $\lceil \tau n \rceil$ for some $\tau \in (0,1/2)$ close enough to but below the value $1/2$ (at and above which $D_{n,q}$ stops being exponentially small compared to $2^n$).

We perform the bounds using some small observations that lead to a short elementary argument. A more systematic entropy argument can be found at \cite{Tao} and \cite{Sawin and Tao} but in the present case would only very marginally improve the bounds at the cost of an additional optimisation argument.

\begin{lemma} \label{Bounds on the two auxiliary quantities}

For $q = \lceil 9n/20 \rceil$, both quantities $D_{n,q}$ and $E_{n,n-2q}^2$ are at most $2^n e^{-n/200}$.

\end{lemma}

\begin{proof}

We begin with the upper bound on $D_{n,q}$. Recall $D_{n,q} = \sum_{i=0}^{q-1} \binom{n}{i}$. For every $i \le \{0,1,\dots,q-1\}$ we have $n/10 - i/5 \ge n/100$, so this inequality still holds after exponentiation, and we may hence write \[D_{n,q} \le e^{-n/100} \sum_{i=0}^{q-1} \binom{n}{i} e^{n/10 - i/5}.\] We may extend the sum on the right-hand side to take place between 0 and n, and then use the Newton binomial formula, obtaining \[D_{n,q} \le e^{-n/100} (e^{1/10} + e^{-1/10})^n\] and therefore the upper bound \[\frac{D_{n,q}}{2^n} \le e^{-n/100} \cosh(e^{1/10})^n.\] Using the upper bound $\cosh(x) \le e^{x^2/2}$ (which follows immediately from term by term comparison of their power series, as $(2t)! \ge 2^t t!$) we obtain the desired inequality $\frac{D_{n,q}}{2^n} \le e^{-n/200}$.

We next move to the upper bound on $E_{n,n-2q}$, and use a very similar argument. Here we start from the fact that for every $i \in \{0,1,\dots,n-2q\}$ we have $8^{-i} \ge 8^{n/10}$, which then provides \[E_{n,n-2q} \le 8^{n/10} \sum_{i=0}^{n-2q} \binom{n}{i} 8^{-i} \le 8^{n/10} (9/8)^n.\] Since $(5/4)^{10} > 8$, we have $8^{n/10} \le 5/4$ so we obtain $E_{n,n-2q} \le (45/32)^n$. Squaring, we obtain \[\frac{E_{n,n-2q}^2}{2^n} \le (1-23/2^{11})^n \le e^{-23n/2^{11}} \le e^{-n/200}, \] establishing the desired estimate. \end{proof}

The proof of Theorem \ref{Main exponential bound} is now finished: substituting the bounds from Lemma \ref{Bounds on the two auxiliary quantities} in the upper bound \eqref{bound on A in terms of both auxiliary quantities} on the size of $A$ provides precisely the bound in Theorem \ref{Main exponential bound}.

\end{document}